\documentclass[a4paper,USenglish,cleveref,autoref,thm-restate]{lipics-v2021}

\hideLIPIcs  %

\usepackage{mathtools}
\usepackage{algorithm}
\usepackage{algpseudocode}

\title{PACE 2026 Solver Description: CherryPicker, a~Heuristic Solver for the Maximum Agreement Forest Problem}

\titlerunning{PACE 2026 Solver Description: CherryPicker} %

\author{Jakub Dziura}{University of Warsaw, Poland}{jdziura10@gmail.com}{}{}
\author{Tomáš Masařík}{University of Warsaw, Poland}{masarik@mimuw.edu.pl}{https://orcid.org/0000-0001-8524-4036}{}

\authorrunning{J. Dziura and T. Masařík} %

\Copyright{Jakub Dziura and Tomáš Masařík} %



\category{PACE Solver Description} %

\relatedversion{} %

\supplement{Code repository}%
\supplementdetails[linktext={https://github.com/jdziura/PACE2026\_CherryPicker}]{URL}{https://github.com/jdziura/PACE2026_CherryPicker} %

\acknowledgements{This is a student submission to the PACE Challenge 2026 because the main contributor, Jakub Dziura, is a full-time student.
The role of Tomáš Masařík was to supervise the project.
The authors would like to thank Piotr Blinowski for valuable discussions in the initial stages of the project.
}%

\nolinenumbers %

\newcommand{\OPT}{\mathrm{OPT}}

\begin{document}

\maketitle

\begin{abstract}
This document contains a short description of the solver CherryPicker for the Maximum Agreement Forest (MAF) problem, submitted to the heuristic and lower-bound tracks of the PACE Challenge 2026.
The solver placed second in the lower-bound track and fourth in the heuristic track.
The heuristic solver combines a small set of standard reduction rules---singleton elimination, common-cherry reduction, and a forced-pendant-cut rule---with an iterated local search (ILS).
For the lower-bound track, the solver uses a column generation method.
\end{abstract}

\section{Introduction and Overview}\label{sec:introduction}

The Rooted Maximum Agreement Forest (MAF) problem for two binary trees is defined as follows.
The input is a pair of rooted trees $(T_0,T_1)$ on the same set of $n$ leaves with labels $\{0,1,\ldots,n-1\}$. 
The task is to find the minimum number of edges $C \subseteq E(T_0) \cup E(T_1)$ such that $T_0-C$ and $T_1-C$ are isomorphic, respecting the labels on leaves after contractions of degree-two vertices.
If $T_0-C$ and $T_1-C$ are isomorphic, we call the resulting object ($T_0-C$ after degree-two contractions) an \emph{agreement forest}.
We refer to a not necessarily minimum set $C \subseteq E(T_0) \cup E(T_1)$ as an \emph{edge cut}.
We say that an edge cut is \emph{valid} if it produces an agreement forest, and \emph{partial} otherwise.
We present algorithms that solve this problem heuristically and with a lower-bound guarantee.
These algorithms were developed for the submission to the PACE Challenge 2026~\cite{pacechallenge}, where the solver placed second in the lower-bound track and fourth in the heuristic track~\cite{pace-results}.

The convention is to count the number of components in the output forest, that is, $\frac{|C|}{2}+1$.
The minimum such number is denoted as $\OPT$.
We define a \emph{cherry} in a forest $F$ as a pair of leaves that share the same parent node in $F$.
Given a pair of forests $(F_0, F_1)$, we say that a pair of distinct leaves $a,b\in X$ is a \emph{conflicting cherry} if it is a cherry in exactly one of $F_0$ or $F_1$.
We would like to point out, unlike many common approaches in the literature that maintain an asymmetric $(\text{tree}, \text{forest})$ pair, a key feature of our algorithms is the full symmetry of operations applied to the trees. 
As reflected in the definitions, we operate on both $T_0$ and $T_1$ explicitly, allowing us to simultaneously consider conflicting cherries and reductions on either side. %

\subsection{Heuristic Algorithm Overview}\label{sec:heuristic-intro}
The heuristic algorithm runs an iterated local search (ILS) loop until it receives a stop signal.
Each subsequent \emph{iteration} starts with a valid edge cut and tries to improve it with the operations described in detail in the subsequent sections.
Within one iteration, our solver maintains a partial edge cut denoted by $C'$ together with the corresponding pair of forests $(F_0\coloneqq T_0-C', F_1\coloneqq T_1-C')$.
See~\cref{alg} for the pseudocode overview.

\begin{algorithm}[t]
\caption{Heuristic algorithm pseudocode.}
\label{alg}
\begin{algorithmic}[1]
\Statex \textbf{Input:} Trees $T_0,T_1$
\Statex \textbf{Output:} A valid edge cut $C$

\State $C \gets$ an initial solution obtained by starting with the partial edge cut $\emptyset$ and repeatedly applying $\Call{Repair}$ and $\Call{Reductions}$.
\State $C^\star \gets C$
\Repeat
  \State $C \gets \Call{Perturb}{C}$
  \While{$C$ is not a valid edge cut}
    \State $D \gets \Call{Repair}{C}$
    \State $C \gets \Call{Reductions}{C\cup D}$
  \EndWhile
  \If{$|C|\le |C^\star|$}
  \State $C^\star \gets C$
  \EndIf
\Until{a stop signal has been received}

\State \Return $C^\star$
\end{algorithmic}
\end{algorithm}

\begin{enumerate}
\item \textbf{Perturbation (\cref{sec:perturbation}).} A subset of edges from a valid edge cut is selected at the start of each iteration to form an initial partial edge cut for the repair loop.
\item \textbf{Repair (\cref{sec:repair}).} Starting from an arbitrary partial edge cut, the solver greedily finds a conflicting cherry and chooses which edges to cut next. This process repeats until a valid edge cut is produced. %
\item \textbf{Reductions (\cref{sec:reductions}).} Whenever an edge is added to a partial edge cut, we exhaustively apply a set of standard reduction rules~\cite{SplitOrDecompose,WBZ13}: singleton elimination, common-cherry reduction, and forced pendant cuts.
\end{enumerate}

A candidate solution updates the incumbent best solution whenever it is no worse than the current best. 
The initial valid edge cut is constructed by starting with $C'=\emptyset$ and running repair/reduce until an agreement forest is reached.

A detailed description of the heuristic algorithm is given in~\cref{sec:heuristic}.

\subsection{Lower-Bound Algorithm Overview}\label{sec:lb-intro}
The lower-bound track provides numbers $a$ and $b$ such that the task is to provide a solution to MAF with at most $\lfloor a\cdot\OPT+b\rfloor$ components.
The lower-bound algorithm can be seen as an extension of our heuristic algorithm. 
The only difference is that before running the ILS stage, we derive a \emph{lower-bound certificate} $k$ such that $k \leq \OPT$. 
Then we run the heuristic local search algorithm described in~\cref{sec:heuristic-intro} until it reaches a number of components at most $\lfloor a\cdot k+b\rfloor$.
For the lower-bound certificate, we implement a solver based on the branch-and-price algorithm by Frohn, Kelk, and Vychytilova~\cite{FKV}. 
We adapt the block-based linear programming (LP) formulation by Olver, Schalekamp, Ster, Stougie, and Zuylen~\cite{olver2023duality} to rooted trees.
A detailed description of the lower-bound certificate generation is given in~\cref{sec:lower_bound}.

\section{Heuristic Algorithm Description: Iterated Local Search}\label{sec:heuristic}
Here, we present a detailed description of the individual steps of our heuristic algorithm.
The initial solution is found by a repair/reductions loop starting with an empty partial edge cut.
See the pseudocode in~\cref{alg} for an overview.

\subsection{Perturbation}\label{sec:perturbation}
Let $C$ be a valid edge cut from the previous iteration. The solver draws, uniformly at random:
\begin{itemize}
    \item a tree index $i \in \{0,1\}$;
    \item an integer count $k \in [k_{\min},k_{\max}]$;
    \item a seed edge $e \in C \cap E(T_i)$.    
\end{itemize}
It then chooses a \emph{discard} set $D \subseteq C \cap E(T_i)$ by one of the following two strategies. 
\begin{itemize}
    \item \textbf{Close-neighborhood} (default): up to $k$ edges of $C \cap E(T_i)$ that are closest to $e$ in $T_i$ (found by breadth-first search).
    \item \textbf{Uniform} (small probability): each edge of $C \cap E(T_i)$ is discarded independently at random with probability $\min\{1, \frac{k}{|C \cap E(T_i)|}\}$.
\end{itemize}
This step outputs a partial edge cut $C'\coloneqq (C\setminus D)\cap E(T_i)$.

\subsection{Repair}\label{sec:repair}

The repair phase can be viewed as a randomized modification of the FPT algorithm of Whidden, Beiko, and Zeh~\cite{WBZ13}. 
At each step, a single move is selected at random (with configurable weights) and applied immediately.

Throughout the algorithm, we maintain an updated set of cherries for both $F_0$ and $F_1$; see~\cref{sec:cherry} for more details.
First, the algorithm selects uniformly at random $i\in \{0,1\}$.
Second, it picks an arbitrary cherry $(a,c)$ from $F_i$.
If $a$ and $c$ are connected in $F_{1-i}$, we proceed as follows.
Let $b_1,\ldots,b_s$ be all the pendant subtrees on the $ac$-path in $F_{1-i}$. 
We select one of the following three moves with probabilities described below.

\begin{enumerate}
\item \textbf{Cut $a$:} cut the edge above $a$ in both forests.
\item \textbf{Cut $c$:} cut the edge above $c$ in both forests.
\item \textbf{Cut the sibling path:} cut the edges above $b_1,\ldots,b_s$ in $F_{1-i}$. %
\end{enumerate}

If $a$ and $c$ are not connected in $F_{1-i}$, we uniformly sample from the first two cases only. 
The algorithm uses the following probabilities when move 3 is available.
We choose move 3 with probability $p(s)$, where $p(2)=\frac{3}{5}$, $p(3)=\frac{1}{2}$, $p(4)=\frac{1}{3}$, and $p(s)=\frac{1}{5}$ for $s \geq 5$ (we favor small $s$). With the remaining probability, we choose move 1 or move 2 uniformly at random.

\subsection{Reductions}\label{sec:reductions}

Whenever edges are added to a partial edge cut, the following standard reduction rules~\cite{SplitOrDecompose,WBZ13} are applied exhaustively.

\begin{enumerate}
\item \textbf{Contraction of degree-two vertices.}

\item \textbf{Singleton reduction:} If a leaf $u$ is an isolated vertex (a singleton component) in $F_i$ but not in $F_{1-i}$, then $u$ must be separated in $F_{1-i}$ as well. We cut the parent edge of $u$ in $F_{1-i}$.

\item \textbf{Common-cherry reduction:} If leaves $a$ and $b$ are siblings in both $F_i$ and $F_{1-i}$, the two forests agree on this pair, so it can be contracted without any cut. We merge $a$ and $b$ into a single leaf in both forests, adding no edge to $C$.

\item \textbf{Forced pendant cut:} Suppose leaves $a$ and $c$ are siblings in some forest $F_i$, while the $ac$-path in $F_{1-i}$ contains exactly one pendant subtree rooted at $b$. Then we cut the edge above $b$.
\end{enumerate}

\section{Lower-Bound Solver}\label{sec:lower_bound}
We describe the LP formulation for the MAF problem~\cite{FKV,olver2023duality} in~\cref{sec:lp}.
In~\cref{sec:SC}, we list the improvements implemented to speed up solving the LP relaxation from~\cref{sec:lp}.
As discussed in the introduction, we finish by running the heuristic algorithm described in~\cref{sec:heuristic} to find a solution that satisfies the computed lower-bound threshold (or runs indefinitely if it is unable to compute such a solution).

\subsection{Linear Program Definition}\label{sec:lp}
We follow the notation given in~\cite{FKV}.
Let $X$ be the set of leaves.
For $Y\subseteq X$, let $V_i[Y]$ denote the internal (non-leaf) vertices of the induced subtree of $T_i$ for $i\in\{0,1\}$. 
Furthermore, let $V[Y]=V_0[Y]\cup V_1[Y]$.
Let $\mathcal{Y}$ be the (exponentially large) family of all sets of leaves that induce a connected component in a valid agreement forest.
This set-partitioning formulation was shown in~\cite{olver2023duality} to be a valid LP relaxation of the (integer) MAF problem. Consequently, the optimal value of its LP relaxation is a lower bound for MAF.

The relaxed \emph{primal LP} formulation is:

\begin{align}
    \min \quad & \sum_{Y \in \mathcal{Y}} a_Y \nonumber \\
    \text{s.t.} \quad & \sum_{\substack{Y \in \mathcal{Y}\\ x \in Y}} a_Y \ge 1 \quad &&\forall x \in X \nonumber \\
    & \sum_{\substack{Y \in \mathcal{Y}\\ v \in V[Y]}} a_Y \le 1 \quad &&\forall v \in V[X] \nonumber \\
    & a_Y \ge 0 \quad &&\forall Y \in \mathcal{Y} \nonumber
\end{align}

Now, we describe the corresponding \emph{dual} program, where $\alpha_x$ is the \emph{coverage dual} of leaf $x\in X$ and $\beta_v$ is the \emph{packing dual} of internal node $v$:

\begin{align}
    \max \quad & \sum_{x \in X} \alpha_x - \sum_{v \in V[X]} \beta_v \nonumber \\
    \text{s.t.} \quad & \sum_{x \in Y} \alpha_x - \sum_{v \in V[Y]} \beta_v \le 1 \quad &&\forall Y \in \mathcal{Y} \label{eq:dualconstraint}  \\
    & \alpha_x \ge 0 \quad &&\forall x \in X \nonumber \\
    & \beta_v \ge 0 \quad &&\forall v \in V[X] \nonumber
\end{align}

We solve this LP with the column generation (CG) method: rather than enumerating $\mathcal{Y}$ explicitly, we maintain $\mathcal{Y}'\subseteq \mathcal{Y}$, which is initially the set of all single-leaf components.
We repeatedly solve the \emph{primal LP} using the HiGHS solver~\cite{highs} over a small subset of columns $\mathcal{Y}'$ (not the whole $\mathcal{Y}$) and then search for a dual constraint indexed by $Y$ (see~\cref{eq:dualconstraint}) that is violated for the current dual solution $(\alpha,\beta)$.
Such a set $Y$ corresponds to a primal \emph{column} (variable) of negative \emph{reduced cost}, defined as $\operatorname{rc}(Y)=1-\sum_{x \in Y} \alpha_x +\sum_{v \in V[Y]} \beta_v$.
We directly use an algorithm based on~\cite[Proposition 1]{FKV} (the rWMAST dynamic program) that finds $Y$ minimizing $\operatorname{rc}(Y)$ in time $\mathcal{O}(n^2)$, and we add $Y$ to the current $\mathcal{Y}'$.
We call this procedure \emph{pricing}.
We repeat until no dual constraint is violated, which means we have found an optimal solution to the relaxed LP.

\subsection{Stabilization and Convergence}\label{sec:SC}
We employ several techniques and heuristics to accelerate convergence:
\begin{enumerate}
    \item \textbf{Warm Starting:} Before column generation, we run a short ILS phase and collect the components present in a valid edge cut $C$.
    From $C$, we use components of $T_0-C\sim T_1-C$ whose size is at most $10$ and add them to the initial $\mathcal{Y}'$.
    \item \textbf{Wentges Smoothing~\cite{Wentges}:} We stabilize the pricing duals using a standard method by Wentges~\cite{Wentges}.
    That is, instead of pricing directly against the raw weights $w_i(u)$ at iteration $i$ (i.e., $\alpha_x$ for a leaf $x$, or $-\beta_v$ for an internal node $v$), we price against smoothed weights $w'_i(u)$ obtained from the recurrence $w'_i(u)=\lambda\, w'_{i-1}(u)+(1-\lambda)\, w_i(u)$, with $w'_0(u) \coloneqq w_0(u)$. 
    Empirically, we set the initial smoothing weight to $\lambda=0.775$ and decay it by a factor of $0.85$ every time smoothed pricing fails to find an improving column (in which case we re-price once at the raw weights $w_i(u)$ before continuing).
    \item \textbf{Early CG Breaking:} 
    Recall that the input gives numbers $a$ and $b$ such that the task is to provide a solution to MAF with at most $\lfloor a\cdot\OPT+b\rfloor$ components.
    Suppose that at some point the primal LP objective value is $\mathrm{obj}$, and let $\kappa$ be the result of (not smoothed) pricing problem.
    Then, setting $\alpha'_x=\frac{\alpha_x}{\kappa}$ and $\beta'_v=\frac{\beta_v}{\kappa}$ is a valid solution to the relaxed dual with objective value $\frac{\mathrm{obj}}{\kappa}$.
    Let $y$ denote the number of components in the best solution found during the warm-start phase. 
    If $y \leq \lfloor\frac{a\cdot \mathrm{obj}}{\kappa} + b\rfloor$, then $y$ already meets the lower-bound requirement and we terminate the column generation phase early.
    \item \textbf{Large Component Penalty:} When rWMAST selects the columns to add to the LP after the pricing phase, we use a scaled reduced cost defined by the formula $\operatorname{rc}'(Y) = \frac{\operatorname{rc}(Y)}{\sqrt{|V[Y]|}}$. This prioritizes columns that describe small subtrees.
    \item \textbf{Batched Column Management:} We employ the following heuristics directly related to column management:
    \begin{enumerate}
        \item At each iteration, we remove from $\mathcal{Y}'$ all columns with reduced cost higher than $0.4$.
        \item We add multiple columns in batches, all found by rWMAST, as follows: In the first iteration, we add at most 10 columns and linearly increase the per-batch capacity up to 400 columns by the tenth iteration, after which the capacity is kept constant. 
        When adding a batch of columns, we skip any candidate block that would reuse a leaf or internal node already covered more than 8 times by blocks accepted earlier in the same batch. 
        This avoids adding near-duplicate overlapping columns and consequently increases the diversity of the column pool added in one batch.
    \end{enumerate}
\end{enumerate}

\section{Practical Considerations}\label{sec:practical}

Here, we include separate issues that were useful in speeding up the performance of the solver but were not essential to the general description of the algorithm.
\subsection{Iteration in Linear Time}\label{sec:cherry}

The most important detail that allows the algorithm to traverse the search space sufficiently fast is performing each perturbation/repair iteration in linear time with respect to the number of leaves in the trees. The key observation is that whenever a cut, merge, or contraction is performed, there are at most $\mathcal{O}(1)$ new candidates for reductions and, similarly, at most $\mathcal{O}(1)$ new cherries introduced in the forests. We maintain a dynamic set of cherries and reduction candidates throughout the algorithm so that each basic tree operation takes amortized constant time.

\subsection{Batched Iterations}
The purpose of this part is to speed up computation in~\cref{sec:perturbation}.
Empirically, the best results on the testing instances are achieved by discarding $(k_{\min}\coloneqq 5)$--$(k_{\max}\coloneqq 50)$ edges from the current valid edge cut. 
For larger instances, this is only a small fraction of the tree size, and the algorithm wastes a lot of time on reapplying similar cuts (as $C\setminus D$ is very similar in many iterations when $|C|\gg|D|$) in each iteration.
For this reason, we introduce \emph{batched iterations}, which perform the repair phase (\cref{sec:repair}) several times on the same partial edge cut obtained by one perturbation.
Efficient rollback is possible as we maintain a stack of the performed operations.
Therefore, repeating $m$ repairs on the forest obtained by discarding $k$ edges from a valid edge cut takes roughly $\mathcal{O}(n + m\cdot k)$, compared to $m$ full perturbation/repair iterations, which run in time $\mathcal{O}(m\cdot n)$.
This approach slightly decreases the number of perturbations considered within a fixed time limit, but it greatly increases the chance of a successful repair that improves the current best solution.
Empirically, we set the batch size to $m=20$.

\bibliography{lit}

\appendix

\end{document}